\documentclass[a4paper,fleqn]{cas-sc}

\usepackage{mymath}
\usepackage{mysettings}
\usepackage{paralist}

\usepackage[numbers]{natbib}

\newcommand{\short}{\text{-}}

\begin{document}
\def\floatpagepagefraction{1}
\def\textpagefraction{.001}

\shorttitle{An improved RBM output error bound}    
\shortauthors{M.\ Feuerle and K.\ Urban}  
\title[mode = title]{An improved output error bound for the Reduced Basis Method}  
\author[1]{Moritz Feuerle}
\ead{moritz.feuerle@uni-ulm.de}
\cormark[1]
\author[1]{Karsten Urban}[orcid=0000-0002-6262-7955]
\ead{karsten.urban@uni-ulm.de}
\affiliation[1]{organization={Ulm University, 
        Institute of Numerical Mathematics},
    addressline={Helmholtzstr.\ 20}, 
    postcode={89081}, 
    city={Ulm},
    postcodesep={},
    country={Germany}}

\cortext[1]{Corresponding author}

\begin{abstract}
Rigorous and online-efficient error bounds for reduced basis approximations often consist of the inverse of the inf-sup constant multiplied by the dual norm of the residual. The latter one can be computed online-efficient using an offline-online affine decomposition. The inf-sup constant is usually replaced by a lower bound computed e.g.\ by the natural-norm successive constraint method (SCM), \cite{HuynhKCHP2010}.

We propose to extend the SCM to output-oriented error bounds for all terms multiplying the affine quantities. This avoids an additional stability estimate in the derivation of error bounds and yields new upper output error bounds. 
Numerical experiments show that these new bounds are much sharper than existing ones with negligible additional computational cost.
\end{abstract}

\begin{keywords}
 Reduced basis method\sep successive constraint method\sep output error control
\end{keywords}

\begingroup
\hypersetup{hypertexnames=false,linktoc=none}
\maketitle
\endgroup

\section{Introduction}\label{sec:intro}

Model reduction of parameterized partial differential equations (PPDE) using the Reduced Basis Method (RBM) has proven to be an efficient tool for multi-query, realtime or cold computing scenarios, \cite{BenneCOW2017,HesthRS2016,QuartMN2015,Urban2023}. A major advantage of the RBM is its possibility for \emph{certification}, i.e., the error can rigorously be bounded by an estimate, which can be computed extremely efficiently.
A standard error estimate is the product of the inverse of the inf-sup constant and the norm of the residual. The latter one can be computed online-efficient by using affine decompositions. The inf-sup constant is not affine in the parameter and thus needs to be replaced by a lower bound to be computed online-efficient, e.g.\ by the natural-norm successive constraint method (SCM),  \cite{HuynhKCHP2010}.
The inverse of the inf-sup constant appears by using a stability estimate for the inverse of (the adjoint of) the differential operator. We propose to avoid this estimate and to extend the SCM to all non-affine quantities. We show that this is indeed possible by a natural-norm SCM and obtain new (output) error bounds,  which are smaller or equal than existing ones with negligible additional computational cost. Numerical experiments show that the new bounds are in fact much sharper than known ones.

\section{Error bounds in the Reduced Basis Method}\label{sec:setting}

Let $U^N\subset U$, $V^N\subset V$ be subspaces of real Hilbert spaces $U$ and  $V$ of dimension $1\ll N\in\mathbb{N}$, representing a stable \enquote{truth} Petrov-Galerkin discretization of a PPDE, \cite{BenneCOW2017,Haasd2017,HesthRS2016,QuartMN2015,Urban2023}. Let $\cP\subset\mathbb{R}^P$ be a compact parameter set and for $\mu\in\cP$ denote by $u^N(\mu)\in U^N$ the \enquote{truth} solution of the PPDE $B(\mu)\, u^N(\mu) = f(\mu)$ in $(V^N)'$, where $B(\mu)\in\cL(U,V')$ and $f(\mu)\in (V^N)'$ are given (well-posedness is assumed). Often, one is not (only) interested in the \emph{state} $u^N(\mu)$, but in some \emph{quantity of interest}
\begin{align*}
    \mathbb{R}\ni s^N(\mu) := \pairing{\ell(\mu), u^N(\mu)}_{U}
    \quad\text{ for some given }\quad
    \ell(\mu)\in U'.
\end{align*}
A reduced model, e.g., a Petrov--Galerkin projection \cite{BrunkSU2019,QuartMN2015} onto reduced (stable) spaces $U_n\subset U^N$, $V_n\subset V^N$ of dimension $n \ll N$ yields a reduced solution $u_n(\mu)\in U_n$ and some reduced output approximation $s_n(\mu)\in\mathbb{R}$ to be detailed below.
For the \emph{state error} $e_n(\mu):=\norm{u^N(\mu)-u_n(\mu)}_{U}$ it holds $e_n(\mu)\le \frac1{\beta(\mu)} \norm{r_n(\mu)}_{(V^N)'}=:\Delta_n(\mu)$ with the residual $r_n(\mu) := f(\mu)-B(\mu)\,u_n(\mu)\in (V^N)'$ and the inf-sup constant $\beta(\mu):=\norm{B(\mu)^{-1}}_{\cL((V^N)',U^N)}^{-1}$. This error bound $\Delta_n(\mu)$ is computable \emph{online-efficient} (i.e., with complexity independent of $N$) if
\begin{compactitem}
    \item the operator $B(\mu)$ and the right-hand side $f(\mu)$ are affine in the parameter, i.e., \begin{equation}\label{eq:affine}
        B(\mu) = \sum_{q=1}^{Q_B}\theta_q^B(\mu)\,B_q,
        \qquad
        f(\mu) = \sum_{q=1}^{Q_f}\theta_q^f(\mu)\,f_q,
        \qquad
        \ell(\mu) = \sum_{q=1}^{Q_\ell}\theta_q^\ell(\mu)\,\ell_q,
    \end{equation}
    with parameter-independent $B_q\in\cL(U,V')$, $f_q\in (V^N)'$, $\ell_q \in (U^N)'$ and $\theta_q^B$, $\theta_q^f$, $\theta_q^\ell:\cP\to\mathbb{R}$;
    \item a lower bound for the inf-sup constant $\beta(\mu)$ is computable in an online-efficient manner. 
\end{compactitem}

\begin{example}\label{Ex:1}
    We detail three cases for bounds of the \emph{output error} $\varrho_n(\mu) := \abs{s^N(\mu)-s_n(\mu)}$.
    \begin{compactenum}[(a)]
        \item For $s_n(\mu):=\pairing{\ell(\mu), u_n(\mu)}_{U}$, the Cauchy-Schwarz inequality and a stability estimate yields
        \begin{equation}\label{eq:err}
            \varrho_n(\mu) = \abs{\pairing{r_n(\mu),B(\mu)^{-*}\ell(\mu)}_{V}}
            \leq \underbrace{\norm{B(\mu)^{-*}\,\ell(\mu)}_{V^N}}_{=: C^{\mathrm{pr}}(\mu)} \,
            \underbrace{\norm{r_n(\mu)}_{(V^N)'}}_{=:\delta^{\mathrm{pr}}_n(\mu)}
            \leq \kern-5pt
            \underbrace{\frac{1}{\beta(\mu)}}_{=: C^{\mathrm{std{\short}pr}}(\mu)}\, \underbrace{\norm{\ell(\mu)}_{(U^N)'}\norm{r_n(\mu)}_{(V^N)'}}_{=:\delta^{\mathrm{std{\short}pr}}_n(\mu)},
        \end{equation}
        recalling that $\beta(\mu)^{-1} = \norm{B(\mu)^{-*}}_{\cL((U^N)',V^N)}=\norm{B(\mu)^{-1}}_{\cL((V^N)',U^N)}$. If also the output $\ell(\mu)$ is affine in the parameter \eqref{eq:affine}, then $\delta^{\mathrm{std{\short}pr}}_n(\mu)$ can be computed in an online-efficient manner.
        \item In a \emph{primal-dual} approach \cite{PiercG2000,PrudhRVMMPT2001}, one uses the RBM for the dual problem $B(\mu)^{*}z^N(\mu)=-\ell(\mu)$ w.r.t.\ spaces $V_{\tilde{n}}^{\mathrm{du}}\subset V^N$ and $U_{\tilde{n}}^{\mathrm{du}}\subset U^N$ of dimension $\tilde{n}\ll N$, denotes the reduced dual solution by $z_{\tilde{n}}(\mu)\in V_{\tilde{n}}^{\mathrm{du}}$ and the \emph{primal-dual reduced output} by  $s_n(\mu):=\pairing{\ell(\mu), u_n(\mu)}_{U}-\pairing{r_n(\mu),z_n(\mu)}_{V}$. Then,
        \begin{equation}\label{eq:err-pd}
            \varrho_n(\mu)
            \leq \underbrace{\norm{B(\mu)^{-*}\, \tilde{r}_{\tilde{n}}(\mu)}_{V^N}}_{=: C^{\mathrm{du}}(\mu)}\, \underbrace{\norm{r_n(\mu)}_{(V^N)'}}_{=:\delta^{\mathrm{du}}_n(\mu)=\delta^{\mathrm{pr}}_n(\mu)}
            \leq \underbrace{\frac{1}{\beta(\mu)}}_{=: C^{\mathrm{std{\short}du}}(\mu) = C^{\mathrm{std{\short}pr}}(\mu)}\,
            \underbrace{
                \norm{\tilde{r}_{\tilde{n}}(\mu)}_{(U^N)'}\,
                \norm{r_n(\mu)}_{(V^N)'}}_{=:\delta^{\mathrm{std{\short}du}}_n(\mu)},
        \end{equation}
        with $\tilde{r}_{\tilde{n}}:=-\ell(\mu)-B(\mu)^{*} z_{\tilde{n}}(\mu)\in (U^N)'$. Due to \eqref{eq:affine}, also $\norm{\tilde{r}_{\tilde{n}}(\mu)}_{(U^N)'}$ can be computed online-efficient.
        \item One can refine \eqref{eq:err} by using Galerkin orthogonality for $s_n(\mu):=\pairing{\ell(\mu), u_n(\mu)}_{U}$. In fact, since $\pairing{r_n(\mu),v_n}_{V}=0$ for all $v_n\in V_n$, one has $s^N(\mu)-s_n(\mu)=\pairing{r_n(\mu),B(\mu)^{-*}\, \ell(\mu)-v_n}_{V}$ for all $v_n\in V_n$, so that
        \begin{equation}\label{eq:err-GO}
            \varrho_n(\mu)
            \leq
            \underbrace{\min_{v_n\in V_n} \norm{B(\mu)^{-*}\,\ell(\mu)-v_n}_{V^N}}_{=:C^{\mathrm{GO}}(\mu)}\,
            \underbrace{\norm{r_n(\mu)}_{(V^N)'}}_{=:\delta^{\mathrm{GO}}_n(\mu)=\delta^{\mathrm{pr}}_n(\mu)}.
        \end{equation}
    \end{compactenum}
\end{example}
We obtain output bounds $\varrho_n(\mu)\le C^{\mathrm{x}}(\mu)\, \delta^{\mathrm{x}}_n(\mu)$, $\mathrm{x}\in\{ \mathrm{pr}, \mathrm{std{\short}pr}, \mathrm{du}, \mathrm{std{\short}du}, \mathrm{GO}\}$, where  $\delta^{\mathrm{x}}_n(\mu)$ is affine in $\mu$, whereas $C^{\mathrm{x}}(\mu)$ is not and needs to be bounded by an SCM. The \enquote{standard} bounds on the most right of \eqref{eq:err} and \eqref{eq:err-pd} are typically used in the RBM, where an SCM for computing an upper bound for $C^{\mathrm{std{\short}pr}}(\mu)$ is applied. We aim to directly use an online-efficient natural norm approximation for $C^{\mathrm{x}}(\mu)$, $\mathrm{x}\in\{ \mathrm{pr}, \mathrm{du}, \mathrm{GO}\}$ multiplying the online-efficient terms $\delta^{\mathrm{x}}_n(\mu)$. Doing so, we can expect sharper bounds since we avoid the stability estimate for $B(\mu)^{-*}$ in the first two cases and benefit from the best approximation in $V_n$ in \eqref{eq:err-GO}.

Note, that $s_n(\mu)$ is defined differently in (b) -- $\mathrm{du}$, $\mathrm{std{\short}du}$ -- as opposed to (a) and (c) --  $\mathrm{pr}$, $\mathrm{std{\short}pr}, \mathrm{GO}$. We will treat these two groups separately in our numerical experiments below.

\section{Natural-Norm Successive Constraint Method (NN--SCM)}\label{sec:nnscm}

\noindent\textbf{Standard/state bound.} We review the NN-SCM for $C^{\textrm{std{\short}pr}}(\mu):=\frac1{\beta(\mu)}$, \cite{HuynhKCHP2010}. It is based upon \emph{anchor parameters} $\bar\mu\in\cP$ to perform computations w.r.t.\ $\bar\mu$ in an offline phase and to transfer it online to some new $\mu\in\cP$ in an online-efficient manner. This is done by computing the natural-norm \cite{FeuerLSU2026,SenVHDNP2006} stability factor
\begin{equation}\label{eq:taudef}
    \tau_{\bar\mu}(\mu)
    := \inf_{u^N\in U^N\nz}\frac{\pairing{B(\mu)\, u^N, R_{V^N}^{-1}\, B(\bar\mu)\, u^N}_{V}}{\norm{B(\bar\mu)u^N}_{(V^N)'}^2},
\end{equation}
where $R_{V^N} \in \cL(V^N,(V^N)')$ is the Riesz operator on $V^N$. Then, $\norm{B(\mu) u^N}_{(V^N)'}\geq\tau_{\bar\mu}(\mu)\,\norm{B(\bar\mu)\, u^N}_{(V^N)'}$, $\norm{B(\mu)^{-*}\, g^N}_{V^N}\leq\frac{\norm{B(\bar\mu)^{-*}\, g^N}_{V^N}}{\tau_{\bar\mu}(\mu)}$ and $\beta(\mu)\geq\beta(\bar\mu)\,\tau_{\bar\mu}(\mu)$ for all $u^N\in U^N$, $g^N\in (U^N)'$, $\mu,\bar\mu\in\cP$,
where the second inequality requires $\tau_{\bar\mu}(\mu)>0$. The first statement holds by \eqref{eq:taudef} and the Cauchy--Schwarz inequality; the second one follows from the first one using  $\norm{B(\mu)^{-*}g^N}_{V^N}=\sup_{u^N\in U^N\nz}\abs{\pairing{u^N,g^N}_{U}}/\norm{B(\mu)u^N}_{(V^N)'}$; the third is shown in \cite[Prop.~3]{HuynhKCHP2010}.
Thereby, $\tau_{\bar\mu}(\mu)$ in \crefl{eq:taudef} is the coercivity constant of the affine operator $B(\mu)^*R_{V^N}^{-1}B(\bar\mu)\in \cL(U^N,(U^N)')$ w.r.t.\  $\norm{B(\bar\mu)\cdot}_{(V^N)'}$, i.e., the classical SCM  \cite{HuynhRSP2007} applied to $\tau_{\bar\mu}(\mu)$ for fixed $\bar\mu$ yields an online-efficient lower bound
$\tau_{\bar\mu}^{\mathrm{SCM}}(\mu)\leq\tau_{\bar\mu}(\mu)$.
Finally, selecting  $\bar{\cP}$ by a greedy procedure, e.g. \cite{Chen2016,HuynhKCHP2010}, and setting $\bar{\cP}(\mu) := \set{\bar\mu\in\bar{\cP} : \tau_{\bar\mu}^{\mathrm{SCM}}(\mu)>0}$, we get a NN-SCM upper bound (UB) by (see also \cite{Chen2016,EdelM2023} for related natural-norm approaches)
\begin{align}\label{eq:Cst}
    C^{\textrm{std{\short}pr}}(\mu)
    =\frac1{\beta(\mu)}
    \le
    C^{\textrm{std{\short}pr}}_{\textrm{UB}}(\mu)
    := \min_{\bar\mu\in\bar{\cP}(\mu)}\frac{1}{\beta(\bar\mu)\,\tau_{\bar\mu}^{\mathrm{SCM}}(\mu)},
    \qquad
    C^{\textrm{std{\short}du}}_{\textrm{UB}}(\mu)=C^{\textrm{std{\short}pr}}_{\textrm{UB}}(\mu).
\end{align}
We are now going to extend the NN-SCM to the goal-oriented error bounds in Example \ref{Ex:1}. While output bounds of the described type appear in \cite{Depar2008,SenVHDNP2006}, we extend the NN--SCM to a general method for output error bounds without changing the SCM core. Again, we denote by $\bar\mu$ some anchor parameter.

\smallskip
\noindent\textbf{Primal bound:} For $C^{\mathrm{pr}}(\mu)$, we set $C^{\mathrm{pr}}_{\bar\mu}(\mu) := \norm{B(\bar\mu)^{-*}\ell(\mu)}_{V^N}$, i.e., $C^{\mathrm{pr}}(\mu) = C^{\mathrm{pr}}_\mu(\mu), \text{ namely for } \bar\mu=\mu$.
The computation of $C_{\bar\mu}(\mu)$ is online-efficient by precomputing  $G_{\bar\mu} := \brackets{\inner{B(\bar\mu)^{-*}\ell_q,B(\bar\mu)^{-*}\ell_{q'}}_V}_{q,q'=1}^{Q_\ell}\in\R^{Q_\ell\times Q_\ell}$ so that $C_{\bar\mu}(\mu)^2 = {\theta^\ell(\mu)^\top G_{\bar\mu}\,\theta^\ell(\mu)}$ with $\theta^\ell(\mu):=(\theta^\ell_q(\mu))^\top_{q=1,...,Q_\ell}$,
using the affine decomposition \eqref{eq:affine}. Then, in the same spirit as \eqref{eq:Cst} above, we get  $C^{\mathrm{pr}}(\mu)
    \leq
    C^{\mathrm{pr}}_{\mathrm{UB}}(\mu) := \min_{\bar\mu\in\bar{\cP}(\mu)} \frac{C^{\mathrm{pr}}_{\bar\mu}(\mu)}{\tau_{\bar\mu}^{\mathrm{SCM}}(\mu)}$.

\smallskip
\noindent\textbf{Primal-dual bound:} The bound is obtained by replacing $C^{\mathrm{pr}}_{\bar\mu}(\mu)$ by $C^{\mathrm{du}}_{\bar\mu}(\mu) := \norm{B(\bar\mu)^{-*}\tilde{r}_{\tilde{n}}(\mu)}_V$  yielding  $C^{\mathrm{du}}_{\mathrm{UB}}(\mu)$. Note, that also $C^{\mathrm{du}}_{\bar\mu}(\mu)$ can be computed online-efficient since $\tilde{r}_{\tilde{n}}(\mu)$ is affine in $\mu$.

\smallskip
\noindent\textbf{Galerkin orthogonality bound:} We replace $C^{\mathrm{pr}}_{\bar\mu}(\mu)$ by $C^{\mathrm{GO}}_{\bar\mu}(\mu):=\min_{v_n\in V_n}\norm{B(\bar\mu)^{-*}(\ell(\mu)-B(\mu)^*v_n)}_V$, i.e., we use the right-hand side $g(\mu):=\ell(\mu)-B(\mu)^*v_n$, which is affine in $\mu$. The minimum over $V_n$ can be realized by solving a least-squares problem of reduced dimension $n$ per anchor $\bar\mu$ and can be solved online-efficient as in least-squares RBMs, see \cite{QuartMN2015}. This yields a bound $C^{\mathrm{GO}}_{\mathrm{UB}}(\mu)$.

\begin{proposition}\label{prop:main}
    Let $\mu\in\cP$ and $\bar\mu\in\bar{\cP}(\mu) \neq\emptyset$, then $C^{\mathrm{x}}(\mu)\le C^{\mathrm{x}}_{\mathrm{UB}}(\mu)$ for $\mathrm{x}\in\{ \mathrm{pr}, \mathrm{std{\short}pr}, \mathrm{du}, \mathrm{std{\short}du}, \mathrm{GO}\}$, as well as
    $C^{\mathrm{GO}}_{\mathrm{UB}}(\mu)
        \le C^{\mathrm{pr}}_{\mathrm{UB}}(\mu)$,  $C^{\mathrm{pr}}(\mu)
        \le C^{\mathrm{std{\short}pr}}_{\mathrm{UB}}(\mu) \,\norm{\ell(\mu)}_{(U^N)'}$ and
    $C^{\mathrm{du}}(\mu)
        \le C^{\mathrm{std{\short}pr}}_{\mathrm{UB}}(\mu) \,\norm{\tilde{r}_{\tilde{n}}}_{(U^N)'}$.
\end{proposition}
\begin{proof}
    The claims $C^{\mathrm{x}}(\mu)\le C^{\mathrm{x}}_{\mathrm{UB}}(\mu)$ follow directly from the SCM, \cite{HuynhKCHP2010}. Choosing $v_n=0$ shows that $C^{\textrm{GO}}_{\bar\mu}(\mu)\le C^{\textrm{pr}}_{\bar\mu}(\mu)$ yielding $C^{\mathrm{GO}}_{\mathrm{UB}}(\mu)\le C^{\mathrm{pr}}_{\mathrm{UB}}(\mu)$. Finally, \eqref{eq:err}, \eqref{eq:err-pd} prove the last two inequalities.
\end{proof}

Let us comment on the latter result. By all \enquote{$\le$} in the statements, we can at least hope that
\begin{compactitem}
    \item the primal and dual bounds are sharper than the respective standard ones;
    \item using the Galerkin orthogonality bound gives a sharper estimate than the primal bound.
\end{compactitem}
\smallskip

\noindent
\textbf{Computational cost.}
All bounds can be computed online-efficient. The differences are just quantitatively:
\begin{compactitem}
    \item $C^{\textrm{std{\short}pr}}(\mu)\, \delta^{\textrm{std{\short}pr}}_n(\mu)$ requires (i) an SCM for $\beta(\mu)$, i.e., precompute $\beta(\bar\mu)$ at each anchor (smallest eigenvalue of a generalized eigenvalue problem), which is needed anyway when using \cite{HuynhKCHP2010} instead of the classical SCM to bound $\tau_{\bar\mu}^{\mathrm{SCM}}(\mu)$, (ii) the entries $\inner{R_{U^N}^{-1}\ell_q, R_{U^N}^{-1}\ell_p)}_U$, $p,q=1,...,Q_\ell$, of the Gramian matrix w.r.t.\ the affine decomposition of $\ell(\mu)$ and (iii) the online-offline computation of the primal residual. Analogously for $C^{\textrm{std{\short}du}}(\mu)\, \delta^{\textrm{std{\short}du}}_n(\mu)$ with the dual residual and a different Gramian.
    \item $C^{\textrm{pr}}(\mu)\, \delta^{\textrm{pr}}_n(\mu)$ requires (i) an SCM for $C^{\textrm{pr}}_{\bar\mu}(\mu)$, (ii) to precompute $G_{\bar\mu}$ at anchor points (solving $Q_\ell$ linear systems each) and (iii) the online-offline computation of the primal residual.
    \item $C^{\textrm{du}}(\mu)\,   \delta^{\textrm{du}}_n(\mu)$ requires (i) an SCM for $C^{\textrm{du}}_{\bar\mu}(\mu)$, (ii) to solve linear systems according to the affine decomposition of the dual residual and (iii) the online-offline computation of the primal residual.
    \item $C^{\textrm{GO}}(\mu)\,   \delta^{\textrm{GO}}_n(\mu)$ requires (i) an SCM for $C^{\textrm{GO}}_{\bar\mu}(\mu)$, (ii) to solve least-squares problems to determine the best reduced error (w.r.t.\ $v_n\in V_n$) and (iii) the online-offline computation of the primal residual.
\end{compactitem}
Regarding the linear systems, $R_{U^N}$ for  $C^{\textrm{std{\short}pr}}$ is the same for all anchors, whereas $B(\bar\mu)^*$ depends on $\bar\mu$. However, $B(\bar\mu)^{-*}$ is already needed in the SCM for $\tau_{\bar\mu}^{\mathrm{SCM}}(\mu)$. Thus, a factorization is usually determined and the cost of the new bounds is negligible w.r.t.\ the total cost of the NN-SCM. The online cost is essentially the same.

\newcommand{\loaddata}[1]{%
    \pgfplotstableread[header=true]{#1.dat}\loadedtable
    \pgfplotstablegetrowsof{\loadedtable}%
    \edef\lastrow{\the\numexpr\pgfplotsretval-1\relax}%
    \pgfplotsinvokeforeach{0,...,\lastrow}{%
        \pgfplotstablegetelem{##1}{key}\of\loadedtable
        \edef\rowkey{\pgfplotsretval}%
        \pgfplotstableforeachcolumn\loadedtable\as\colname{%
            \pgfplotstablegetelem{##1}{\colname}\of\loadedtable
            \expandafter\xdef\csname data@#1@\rowkey @\colname\endcsname{\pgfplotsretval}%
        }%
    }%
}
\newcommand{\dataval}[3]{%
    \ifcsname data@#1@#2@#3\endcsname
        \csname data@#1@#2@#3\endcsname
    \else
        \errmessage{No entry #2, #3 in #1.dat}%
    \fi
}
\loaddata{problem}
\loaddata{fair_comparison}
\loaddata{fair_comparison_core}
\loaddata{greedy_comparison}

\newcommand{\printfixed}[2]{\pgfmathprintnumber[fixed, fixed zerofill, precision=#1]{#2}}
\newcommand{\printsci}[2]{\pgfmathprintnumber[sci, sci zerofill, precision=#1]{#2}}

\newcommand{\problemval}[1]{\pgfmathprintnumber[fixed, precision=4]{\dataval{problem}{#1}{value}}}  
\newcommand{\fairfixed}[3]{\printfixed{#1}{\dataval{fair_comparison}{#2}{#3}}}      
\newcommand{\fairsci}[3]{\printsci{#1}{\dataval{fair_comparison}{#2}{#3}}}          
\newcommand{\fairfixedcore}[2]{\printfixed{#1}{\dataval{fair_comparison_core}{#2}{value}}}  
\newcommand{\greedyfixed}[3]{\printfixed{#1}{\dataval{greedy_comparison}{#2}{#3}}}  

\newcommand{\greedysci}[3]{\printsci{#1}{\dataval{greedy_comparison}{#2}{#3}}}      

\definecolor{plotblue}{RGB}{0,114,178}
\definecolor{plotorange}{RGB}{213,94,0}
\definecolor{plotgreen}{RGB}{0,158,115}

\pgfplotsset{
    bound std-pr/.style = {plotblue},
    bound pr/.style     = {plotorange},
    bound GO/.style     = {plotgreen},
    bound std-du/.style = {plotblue},
    bound du/.style     = {plotorange},
    error plot/.style   = {
        width = 0.46\linewidth,
        height = 0.293\linewidth,
        grid = major,
        grid style = {gray!25},
        tick label style = {font=\footnotesize},
        label style = {font=\small},
        title style = {font=\small},
        legend style = {font=\footnotesize, draw=none, fill=white, fill opacity=0.8, text opacity=1, inner sep=1pt, /tikz/every even column/.append style={column sep=0.6em}},
        legend cell align = left,
        every axis plot/.append style = {semithick, mark size=1.1pt},
    },
}
\pgfplotsset{limits only/.style = {draw=none, mark=none, forget plot}}

\section{Numerical Experiments}\label{sec:numerics}

In our numerical experiments\footnote{The source code for all experiments can be found on  \url{https://github.com/mfeuerle/ulmRBM/tree/nn-scm-paper}}, we address the questions (1) how sharp are the new output error bounds compared to existing ones, (2) how much smaller do the reduced models get using the new bounds for the basis generation and (3) how is the comparison of online and offline timings?

\noindent
\textbf{Model problem.} In order to study an example with $U\ne V$ (Petrov-Galerkin), we consider the instationary parametric heat equation on $I\times\Omega := (0,1)\times(0,1)^2$, where $\Omega$ is divided into $\problemval{blocks_x}\times\problemval{blocks_y}$ blocks $\Omega_i$ with heat conductivities $\mu_i$, $i=1,\dots,\problemval{n_mu}$, i.e., $\mu\in\cP := [\mu_{\min},\mu_{\max}]^{\problemval{n_mu}}$ with $\mu_{\min} = \problemval{mu_min}$, $\mu_{\max} = \problemval{mu_max}$, in strong form
\begin{align*}
     & B(\mu)\, u(t,x;\mu):=
    \partial_t u(t,x;\mu) - \nabla_x\cdot\parens[\Big]{\sum_{i=1}^{\problemval{n_mu}} \mu_i\, \mathbb{1}_{\Omega_i}(x)\, \nabla_x u(t,x;\mu)} = 0
    \quad \text{for } (t,x) \in I\times\Omega, \\
     & u(0,x;\mu)=0 \text{ for } x\in\Omega,
    \qquad\qquad
    u(t,x;\mu)=0 \text{ for } x\in \Gamma_{\textrm{D}}:=[0,1] \times \{1\},\, t\in I,
    \\
     & \frac{\partial}{\partial n} u(t,x;\mu)=1 \text{ for }
    x\in\Gamma_{\textrm{N,in}}:= [0,1] \times \{0\},
    \quad
    \frac{\partial}{\partial n} u(t,x;\mu)=0 \text{ for }
    x\in\Gamma_{\textrm{N,iso}}:= \{0,1\}\times [0,1] ,\, t\in I,
\end{align*}
i.e., zero initial condition, unit inflow from the bottom, isolation at the left and right boundary and zero temperature on the top (cooling). We consider the output $s(\mu):= \int_I \int_{\Gamma_{\textrm{D}}} \frac{\partial}{\partial n} u(t,x;\mu)\, dx\, dt$ (energy) and use a space-time variational form \cite{DautrayLions1992,SchwabStevenson2009} for $V:=L_2(I; H^1_{\mathrm{D}}(\Omega))$ and $U:=H^1_{\{0\}}(I; H^{-1}(\Omega))\cap V$ with $\norm{u}_U^2 := \norm{\dot{u}}_{L_2(I;H^{-1}(\Omega))}^2 + \norm{u}_V^2 + \norm{u(T)}_{L_2(\Omega)}^2$, \cite{UrbanP2012,UrbanPatera2014}.
For the \enquote{truth}, we use the tensor product space-time discretization in  \cite{UrbanP2012,UrbanPatera2014} with step sizes are $\Delta t = \frac{1}{\problemval{dt_inv}}$ in time and $h_1 = \frac{1}{\problemval{hx_inv}}$, $h_2 = \frac{1}{\problemval{hy_inv}}$ in the two space directions,  yielding $N=\problemval{N}$.
We compare the bounds $\varrho_n(\mu) \le C^{\mathrm{x}}_{\mathrm{UB}}(\mu)\,\delta^{\mathrm{x}}_n(\mu)$ and distinguish between (a,c) in Example \ref{Ex:1}, i.e., $\mathrm{x}\in\{\mathrm{std{\short}pr}, \mathrm{pr}, \mathrm{GO}\}$, and (b), $\mathrm{x}\in\{\mathrm{std{\short}du}, \mathrm{du}\}$, since the definition of  $s_n(\mu)$ differs.
\smallskip

\noindent\textbf{Sharpness and cost of the error bounds.}
In order to compare all bounds, we construct reduced models $U_n$, $V_n$ by a strong greedy using the state error on a training set $\cP_{\mathrm{train}}$. We report results for $n=\problemval{fair_n}$ and $|\cP_{\mathrm{train}}|=\problemval{fair_n_train}$. Since all bounds are based on a NN-SCM core (anchors $\bar\mu\in\bar{\cP}$ and corresponding $\tau_{\bar\mu}^{\mathrm{SCM}}$) we use the same $\fairfixedcore{0}{anchors}$ anchors $\bar{\cP}$ and the same $\tau_{\bar\mu}^{\mathrm{SCM}}$ for all bounds.
We investigate the effectivity $\eta_{\mathrm{total}}(\mu)$, where
\begin{equation*}
    \eta_{\mathrm{total}}(\mu) := {\frac{C^{\mathrm{x}}_{\mathrm{UB}}(\mu)\,\delta^{\mathrm{x}}_n(\mu)}{\varrho_n(\mu)}}
    =
    \frac{C^{\mathrm{x}}_{\mathrm{UB}}(\mu)}{C^{\mathrm{x}}(\mu)}
    \cdot
    \frac{C^{\mathrm{x}}(\mu)\,\delta^{\mathrm{x}}_n(\mu)}{\varrho_n(\mu)}=:\eta_{\mathrm{NN-SCM}}(\mu) \cdot \eta_{\mathrm{struc}}(\mu),
\end{equation*}
which shows that an overestimation of $\varrho_n(\mu)$ may arise from the SCM-bound (effectivity $\eta_{\mathrm{NN-SCM}}(\mu)$) and the structural bounds \crefl{eq:err,eq:err-pd,eq:err-GO} (due to Cauchy-Schwarz, effectivity $\eta_{\mathrm{struc}}(\mu)$). In order to quantify the improvement, we further compare the bounds (with estimated and exact constants) within their group, i.e.,
\begin{equation*}
    \gamma_{\mathrm{UB}}(\mu) := \frac{C^{\mathrm{c}}_{\mathrm{UB}}(\mu)\,\delta^{\mathrm{c}}_n(\mu)}{C^{\mathrm{x}}_{\mathrm{UB}}(\mu)\,\delta^{\mathrm{x}}_n(\mu)},
    \qquad
    \gamma_{\mathrm{exact}}(\mu) := \frac{C^{\mathrm{c}}(\mu)\,\delta^{\mathrm{c}}_n(\mu)}{C^{\mathrm{x}}(\mu)\,\delta^{\mathrm{x}}_n(\mu)},
\end{equation*}
with $\mathrm{c}=\mathrm{std{\short}pr}$ for $\mathrm{x}\in\{\mathrm{pr},\mathrm{GO}\}$ and $\mathrm{c}=\mathrm{std{\short}du}$ for $\mathrm{x}=\mathrm{du}$. \Cref{tab:performance,tab:comparison} show the results on a random test set of $\problemval{fair_n_test}$ parameters, \cref{fig:slice} the bounds along a slice in the parameter domain. We observe that
\begin{table}[ht]
    \centering
\newcommand{\fairpercent}[2]{%
    \ifnum\fpeval{\dataval{fair_comparison}{#1}{#2} < 0.1}=1
        $<$\,0.1\,\%%
    \else
        \fairfixed{1}{#1}{#2}\,\%%
    \fi}
\newcommand{\fairrow}[1]{%
    #1
    & \fairsci{1}{#1}{total_min} & \fairsci{1}{#1}{total_median} & \fairsci{1}{#1}{total_max}
    & \fairfixed{1}{#1}{scm_min} & \fairfixed{1}{#1}{scm_median} & \fairfixed{1}{#1}{scm_max}
    & \fairsci{1}{#1}{struc_min} & \fairsci{1}{#1}{struc_median} & \fairsci{1}{#1}{struc_max}
    & \fairpercent{#1}{offline_percent}
    & \fairfixed{1}{#1}{online_ms}\,ms}
\small
\setlength{\tabcolsep}{4.5pt}
\begin{tabular}{c|ccc|rrr|ccc|r|r}
    \hline
     & \multicolumn{3}{c|}{$\eta_{\mathrm{total}}$}
     & \multicolumn{3}{c|}{$\eta_{\mathrm{NN-SCM}}$}
     & \multicolumn{3}{c|}{$\eta_{\mathrm{struc}}$}
     &
     & \\
    Bound
     & Min                                           & Median & Max
     & Min                                           & Median & Max
     & Min                                           & Median & Max
     & \multicolumn{1}{c|}{Offline}
     & \multicolumn{1}{c}{Online} \\
    \hline
    \fairrow{std-pr} \\
    \fairrow{pr} \\
    \fairrow{GO} \\
    \hline
    \fairrow{std-du} \\
    \fairrow{du} \\
    \hline
\end{tabular}
    \caption{Effectivities over a test set. Offline: additional offline time for the bound relative to the training time of the NN-SCM core ($\fairfixedcore{1}{time_s}\,$s). Online: average time to evaluate the bound for one parameter without the reduced solution.}
    \label{tab:performance}
\end{table}
\begin{table}[pos=t,width=0.47\textwidth]
    \begin{minipage}[t]{0.47\textwidth}
        \centering
\newcommand{\ratiorow}[1]{%
    #1
    & \fairfixed{1}{#1}{gain_min} & \fairfixed{1}{#1}{gain} & \fairfixed{1}{#1}{gain_max}
    & \fairfixed{1}{#1}{gain_exact_min} & \fairfixed{1}{#1}{gain_exact} & \fairfixed{1}{#1}{gain_exact_max}}
\small
\setlength{\tabcolsep}{4.5pt}
\begin{tabular}{c|rrr|rrr}
    \hline
     & \multicolumn{3}{c|}{$\gamma_{\mathrm{UB}}$}
     & \multicolumn{3}{c}{$\gamma_{\mathrm{exact}}$} \\
    Bound
     & Min & Median & Max
     & Min & Median & Max \\
    \hline
    \ratiorow{pr} \\
    \ratiorow{GO} \\
    \hline
    \ratiorow{du} \\
    \hline
\end{tabular}
        \caption{Ratio of the standard bound over the new bound of the same group over the test set.}
        \label{tab:comparison}
    \end{minipage}%
    \hfill
    \begin{minipage}[t]{0.49\textwidth}
        \centering
\newcommand{\greedyonlinescm}[1]{%
    \ifcsname data@greedy_comparison@#1@online_scm_ms\endcsname
        \greedyfixed{1}{#1}{online_scm_ms}\,ms%
    \else
        --%
    \fi}
\newcommand{\greedyrow}[1]{%
    #1
    & \greedyfixed{0}{#1}{n}
    & \greedyfixed{0}{#1}{anchors}
    & \greedyfixed{1}{#1}{scm_s}\,s & \greedyfixed{1}{#1}{offline_s}\,s
    & \greedyonlinescm{#1} & \greedyfixed{1}{#1}{online_ms}\,ms}
\small
\setlength{\tabcolsep}{3.5pt}
\begin{tabular}{c|r|r|rr|rr}
    \hline
    &
    &
    & \multicolumn{2}{c|}{Offline}
    & \multicolumn{2}{c}{Online} \\
    Bound
    & \multicolumn{1}{c|}{$n$}
    & \multicolumn{1}{c|}{$|\bar{\cP}|$}
    & NN-SCM & Total
    & NN-SCM & Total \\
    \hline
    \greedyrow{std-pr} \\
    \greedyrow{pr} \\
    \greedyrow{GO} \\
    \hline
    \greedyrow{std-du} \\
    \greedyrow{du} \\
    \hline
\end{tabular}
        \caption{Weak greedy up to $\varepsilon_{\mathrm{tol}}$: Offline: NN-SCM and in total, incl. weak greedy. Online: average per $\mu$, NN-SCM bound and in total, incl. reduced solution.}
        \label{tab:greedy}
    \end{minipage}
\end{table}
\begin{figure}[pos=tb]
    \centering
\begin{tikzpicture}
    \begin{groupplot}[
        error plot,
        width = 0.535\linewidth,
        group style = {group size=2 by 1, horizontal sep=0.03\linewidth, yticklabels at=edge left, ylabels at=edge left},
        xmode = log, ymode = log,
        enlarge x limits = 0.04,
        xlabel = {$\mu_1$},
        ylabel = {output error and bounds},
        xtick = {0.1,0.2,0.5,1,2,5,10},
        xticklabel = {\pgfmathparse{exp(\tick)}\pgfmathprintnumber[fixed, precision=2]{\pgfmathresult}},
    ]
        \nextgroupplot[title={primal}, legend columns=-1, legend style={at={(0.42,0.02)}, anchor=south}]
        \pgfplotsinvokeforeach{error,std-du,du}{
            \addplot[limits only] table[x=mu1, y=#1] {fair_comparison_slice_du.dat};
        }
        \addplot[black, thick] table[x=mu1, y=error] {fair_comparison_slice_primal.dat};
        \addlegendentry{$\varrho_n(\mu)$}
        \pgfplotsinvokeforeach{std-pr,pr,GO}{
            \addplot[bound #1, mark=*] table[x=mu1, y=#1] {fair_comparison_slice_primal.dat};
            \addlegendentry{#1}
        }
        \nextgroupplot[title={primal-dual}, legend columns=-1, legend style={at={(0.02,0.97)}, anchor=north west}]
        \pgfplotsinvokeforeach{error,std-pr,pr,GO}{
            \addplot[limits only] table[x=mu1, y=#1] {fair_comparison_slice_primal.dat};
        }
        \addplot[black, thick] table[x=mu1, y=error] {fair_comparison_slice_du.dat};
        \addlegendentry{$\varrho_n(\mu)$}
        \pgfplotsinvokeforeach{std-du,du}{
            \addplot[bound #1, mark=*] table[x=mu1, y=#1] {fair_comparison_slice_du.dat};
            \addlegendentry{#1}
        }
    \end{groupplot}
\end{tikzpicture}
    \caption{Output error $\varrho_n(\mu)$ and error bounds $C^{\mathrm{x}}_{\mathrm{UB}}(\mu)\delta^{\mathrm{x}}_n(\mu)$ over $\mu_1$, for $\mu_i = 1$, $i=2,\dots,\problemval{n_mu}$ and $n=\problemval{fair_n}$.}
    \label{fig:slice}
\end{figure}
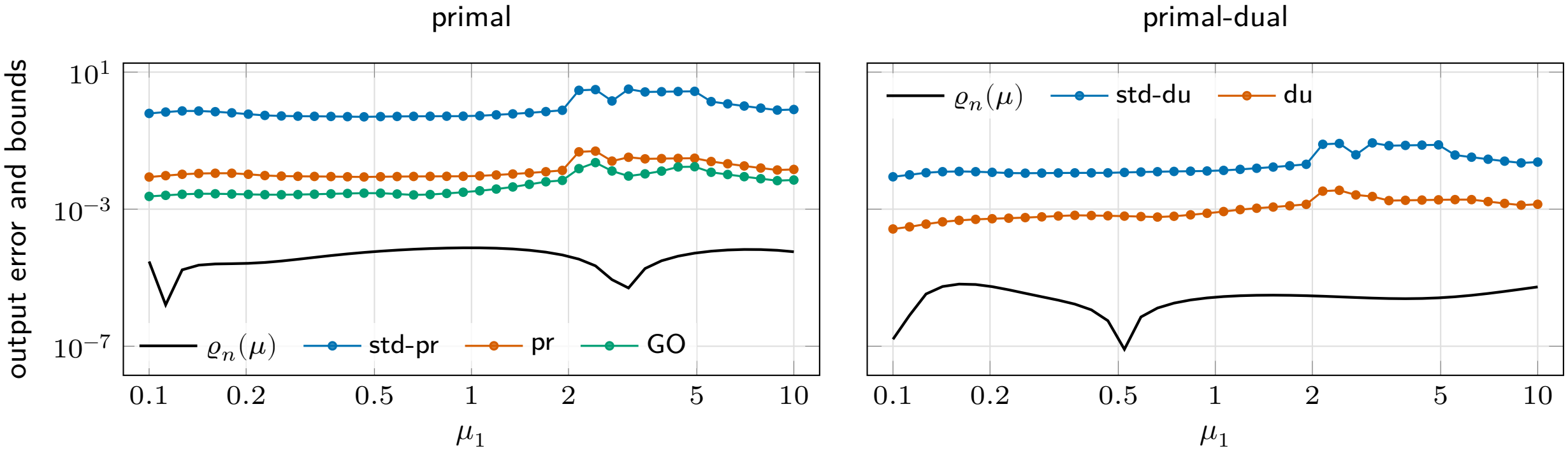
\begin{compactitem}
    \item \textbf{the new bounds are more than one order of magnitude sharper}: In the median of $\gamma_{\mathrm{UB}}$ over the test set, {$\mathrm{pr}$} is smaller than {$\mathrm{std{\short}pr}$} by a factor of $\fairfixed{0}{pr}{gain}$, {$\mathrm{GO}$} by a factor of $\fairfixed{0}{GO}{gain}$, and {$\mathrm{du}$} is smaller than {$\mathrm{std{\short}du}$} by a factor of $\fairfixed{0}{du}{gain}$. Using Galerkin orthogonality thus gains another factor of about $\fairfixedcore{0}{pr_over_GO}$ over {$\mathrm{pr}$}.
    \item \textbf{the gain is due to the avoided stability estimate}: The NN-SCM overestimates all constants by a similar factor, $\fairfixedcore{1}{scm_median_min}$ to $\fairfixedcore{1}{scm_median_max}$ in the median. The improvement comes from $\eta_{\mathrm{struc}}$. The large maxima of $\eta_{\mathrm{total}}$ and $\eta_{\mathrm{struc}}$ occur for $\mu\in\cP$, where $\varrho_n(\mu)$ is almost zero (black curves in \cref{fig:slice}).
    \item \textbf{the additional cost is small}: The offline cost is dominated by the common core. The new bounds {$\mathrm{pr}$} and {$\mathrm{du}$} add at most $\fairfixedcore{1}{new_offline_percent_max}\%$ to it and are online about as fast as the classical ones. Only {$\mathrm{GO}$} is more expensive, with $\fairfixed{1}{GO}{offline_percent}\%$ offline and about $\fairfixed{0}{GO}{online_ms}\,$ms instead of $\fairfixed{0}{std-pr}{online_ms}\,$ms online, due to the least-squares problems.
\end{compactitem}

\begin{figure}
    \centering
\begin{tikzpicture}
    \begin{groupplot}[
        error plot,
        height = 0.38\linewidth,
        width = 0.535\linewidth,
        group style = {group size=2 by 1, horizontal sep=0.03\linewidth, yticklabels at=edge left, ylabels at=edge left},
        ymode = log,
        enlarge x limits = 0.04,
        xlabel = {$n$},
        ylabel = {maximum over $\cP_{\mathrm{train}}$},
    ]
        \nextgroupplot[title={primal}, legend columns=1, legend style={at={(0.98,0.97)}, anchor=north east}]
        \pgfplotsinvokeforeach{std-du,du}{
            \addplot[limits only] table[x expr=1, y=bound] {greedy_comparison_#1.dat};
            \addplot[limits only] table[x expr=1, y=error] {greedy_comparison_#1.dat};
        }
        \pgfplotsinvokeforeach{std-pr,pr,GO}{
            \addplot[bound #1, mark=*] table[x=n, y=bound] {greedy_comparison_#1.dat};
            \addlegendentry{#1}
            \addplot[bound #1, thick, forget plot] table[x=n, y=error] {greedy_comparison_#1.dat};
        }
        \draw[black, dashed, semithick] ({rel axis cs:0,0}|-{axis cs:1,\dataval{problem}{greedy_tol}{value}})
            -- ({rel axis cs:1,0}|-{axis cs:1,\dataval{problem}{greedy_tol}{value}});
        \addlegendimage{black, dashed, semithick}
        \addlegendentry{$\varepsilon_{\mathrm{tol}}$}
        \nextgroupplot[title={primal-dual}, legend columns=1, legend style={at={(0.98,0.97)}, anchor=north east}]
        \pgfplotsinvokeforeach{std-pr,pr,GO}{
            \addplot[limits only] table[x expr=1, y=bound] {greedy_comparison_#1.dat};
            \addplot[limits only] table[x expr=1, y=error] {greedy_comparison_#1.dat};
        }
        \pgfplotsinvokeforeach{std-du,du}{
            \addplot[bound #1, mark=*] table[x=n, y=bound] {greedy_comparison_#1.dat};
            \addlegendentry{#1}
            \addplot[bound #1, thick, forget plot] table[x=n, y=error] {greedy_comparison_#1.dat};
        }
        \draw[black, dashed, semithick] ({rel axis cs:0,0}|-{axis cs:1,\dataval{problem}{greedy_tol}{value}})
            -- ({rel axis cs:1,0}|-{axis cs:1,\dataval{problem}{greedy_tol}{value}});
        \addlegendimage{black, dashed, semithick}
        \addlegendentry{$\varepsilon_{\mathrm{tol}}$}
    \end{groupplot}
\end{tikzpicture}
    \caption{Greedy decay: maximal error bound $C^{\mathrm{x}}_{\mathrm{UB}}(\mu)\delta^{\mathrm{x}}_n(\mu)$ (with markers) and maximal output error $\varrho_n(\mu)$ (same color, without markers) on $\cP_{\mathrm{train}}$ over the basis size $n$ of the weak greedy. Each greedy stops when the bound reaches $\varepsilon_{\mathrm{tol}}$.}
    \label{fig:greedy}
\end{figure}
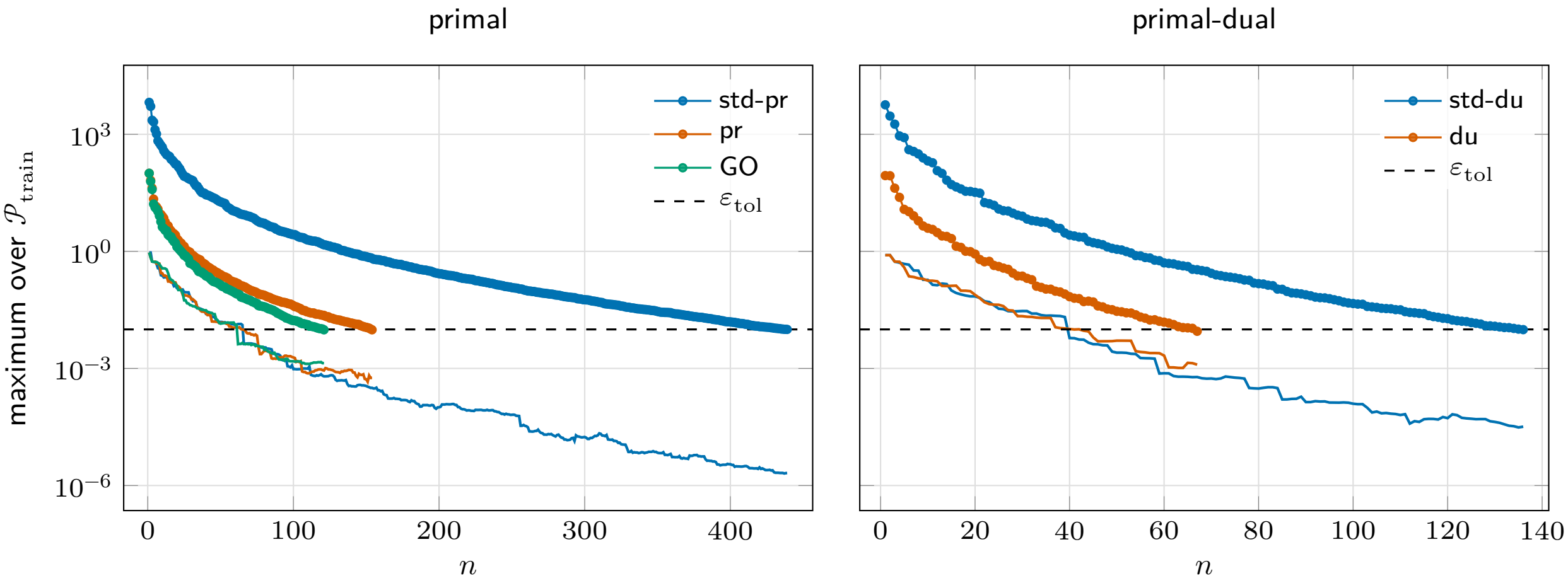

\noindent\textbf{Size of the reduced models.}
Finally, we use the new bounds in a weak greedy method to determine the reduced models. We first train a NN-SCM for the respective constant by \cite{Chen2016}, choose $|\cP_{\textrm{train}}|=\problemval{greedy_n_train}$ and stop the greedy as soon as the maximal error bound on $\cP_{\textrm{train}}$ is below the tolerance $\varepsilon_{\mathrm{tol}} = \problemval{greedy_tol}$. The results are shown in \cref{fig:greedy,tab:greedy}.
For the new bounds, we observe
\begin{compactitem}
    \item \textbf{much smaller reduced models}: For the same tolerance, we get $n_{\mathrm{std{\short}pr}}=\greedyfixed{0}{std-pr}{n}$ basis functions,  $n_{\mathrm{pr}}=\greedyfixed{0}{pr}{n}$ and $n_{\mathrm{GO}}=\greedyfixed{0}{GO}{n}$. In the primal-dual case,  $n_{\mathrm{du}}=\greedyfixed{0}{du}{n}$ instead of $n_{\mathrm{std-du}}=\greedyfixed{0}{std-du}{n}$ (for primal \emph{and} dual model).
    \item \textbf{faster decay of {$\mathrm{GO}$} compared to {$\mathrm{pr}$}}: Both bounds decay exponentially, but {$\mathrm{GO}$} converges slightly faster. The reason is that $C^{\mathrm{pr}}(\mu)$ does not depend on $n$, whereas $C^{\mathrm{GO}}(\mu)$ decreases for increasing $n$.
    \item \textbf{that the true error hardly depends on the training bound}: The true errors $\varrho_n(\mu)$ (without markers) decay similarly in $n$, no matter which bound selected the parameters.
    \item \textbf{the offline time is dominated by the NN-SCM}, which is about the same time for all constants, only {$\mathrm{GO}$} is slightly more expensive.
    \item \textbf{{$\mathrm{pr}$} and {$\mathrm{du}$} are offline most efficient in their group}.
    \item \textbf{{$\mathrm{pr}$} is online most efficient in its group, {$\mathrm{du}$} is on par}: {$\mathrm{GO}$} yields the smallest primal model, but the cost of the  least-squares problems is significant.
\end{compactitem}
In summary, {$\mathrm{pr}$} and {$\mathrm{du}$} can replace the classical bounds {$\mathrm{std{\short}pr}$} and {$\mathrm{std{\short}du}$} at almost no additional cost and yield considerably smaller reduced models, {$\mathrm{GO}$} is the sharpest primal bound and pays off, if the size of the reduced model matters more than the online time of the bound.

\end{document}